\documentclass[11pt,reqno,a4paper]{amsart}
\usepackage[T1]{fontenc}
\usepackage{amsmath,amssymb}
\usepackage{newpxtext,newpxmath,microtype}
\usepackage[left=29mm,right=29mm,top=27mm,bottom=27mm,headheight=14pt]{geometry}
\usepackage{array,booktabs,float}
\usepackage[hidelinks]{hyperref}
\usepackage{bookmark}
\usepackage{tikz}
\hypersetup{pdfauthor={Roberto Mossa and Giovanni Placini},
  pdftitle={Minimal symplectic atlases of flag manifolds}}
\makeatletter
\@ifundefined{subjclassname@2020}{\@namedef{subjclassname@2020}{\textup{2020} Mathematics Subject Classification}}{}
\makeatother
\numberwithin{equation}{section}
\newtheorem{theorem}{Theorem}[section]
\newtheorem{proposition}[theorem]{Proposition}
\newtheorem{lemma}[theorem]{Lemma}
\newtheorem{corollary}[theorem]{Corollary}
\theoremstyle{remark}
\newtheorem{remark}[theorem]{Remark}
\newcommand{\CP}{\mathbb{C}\mathrm{P}}
\newcommand{\C}{\mathbb C}
\newcommand{\R}{\mathbb R}
\newcommand{\SB}{S_{\mathcal B}}
\newcommand{\om}{\omega_0}
\DeclareMathOperator{\Gr}{Gr}
\DeclareMathOperator{\vol}{vol}
\DeclareMathOperator{\Int}{int}
\DeclareMathOperator{\pr}{pr}
\newcommand{\FS}{\mathrm{FS}}
\newcommand{\cG}{c_{\mathrm G}}

\title{Minimal symplectic atlases of flag manifolds}

\author{R.~Mossa}
\address{Dipartimento di Matematica e Informatica, Universit\`a di Cagliari, Via Ospedale 72,
	09124 Cagliari, Italy}
\email{roberto.mossa@unica.it}

\author{G.~Placini}
\address{Dipartimento di Matematica e Informatica, Universit\`a di Cagliari, Via Ospedale 72,
	09124 Cagliari, Italy}
\email{giovanni.placini@unica.it}

\date{}

\begin{document}

\begin{abstract}
We determine the least number of open symplectic balls needed to cover a complex
flag manifold with respect to any K\"ahler form. In particular, if the manifold has complex dimension $n$ and $a$ is the smallest area of a simple Schubert curve, its Gromov width is $a$
and its covering number is the larger of $n+1$ and
$\lfloor n!\operatorname{vol}(M,\omega)/a^n\rfloor+1$.
This answers a question of Rudyak and Schlenk \cite{RudyakSchlenk2007MinimalAtlasesSymplectic} for the specific case of flag manifolds.
The proof relies on the construction of minimal symplectic atlases for Hermitian symmetric spaces of compact type, including products with
arbitrary weights on their factors. Moreover, we construct minimal atlases in
which every ball's capacity equals the Gromov width.
For the standard K\"ahler form the covering number is $\max\{n+1,D+1\}$, where $D$
is the degree of the minimal homogeneous embedding.
The minimal atlas of the quadric in $\CP^3$ is constructed explicitly as it is not covered by the general construction.
\end{abstract}
\maketitle

\section{Introduction}\label{sec:introduction}

A symplectic ball in a symplectic manifold $(M,\omega)$ of real dimension
$2n$ is the image of a symplectic embedding of an open Euclidean ball
$B^{2n}(r)$ with its standard form $\om=\sum_{j=1}^n dx_j\wedge dy_j$.
Its capacity is $\pi r^2$. Following Rudyak and
Schlenk~\cite{RudyakSchlenk2007MinimalAtlasesSymplectic}, we write
$\SB(M,\omega)$ for the least number of symplectic balls that cover $M$.
The balls may have different radii and their images may overlap. Their
parametrizations give a \emph{minimal symplectic atlas} when this least
number is attained.

For a closed connected symplectic manifold, Rudyak and Schlenk give two
lower bounds for $\SB$. One is the least number $B(M)$ of smooth open
balls covering $M$. The other is
\[
  \Gamma(M,\omega)=
   \left\lfloor\frac{n!\,\vol(M,\omega)}{\cG(M,\omega)^n}\right\rfloor+1,
\]
where the Gromov width $\cG(M,\omega)$ is the supremum of the capacities
of the symplectic balls in $M$. They asked whether $\SB$ always equals
$\max\{B(M),\Gamma(M,\omega)\}$ and proved the equality when this maximum
is at least $2n+1$~\cite[p.~813, Theorem~1(i)]{RudyakSchlenk2007MinimalAtlasesSymplectic}.

Let $M=G/P$ be a positive-dimensional flag manifold of a connected complex
semisimple group, with its usual complex structure. The simple Schubert
curves $\Sigma_i$ are the one-dimensional Schubert varieties indexed by
the marked simple roots, including the roots of all factors when $M$ is a
product. Their classes form a basis of $H_2(M;\mathbb R)$.
Our first result determines the covering number for every K\"ahler form
on $M$.

\begin{theorem}\label{thm:flags}
Let $M=G/P$ have complex dimension $n\ge1$, let $\omega$ be a K\"ahler
form on $M$, and put $a=\min_i\int_{\Sigma_i}\omega$. Then
$\cG(M,\omega)=a$ and
\[
   \SB(M,\omega)=\max\{n+1,\Gamma(M,\omega)\}
   =\max\left\{n+1,\
        \left\lfloor\frac{n!\,\vol(M,\omega)}{a^n}\right\rfloor+1\right\}.
\]
\end{theorem}

A flag manifold is simply connected, and $B(M)=n+1$ by
\cite[Proposition~1(i) and (3)]{RudyakSchlenk2007MinimalAtlasesSymplectic}.
The theorem therefore settles the question of Rudyak and Schlenk on this
class of manifolds.

Our second result concerns the capacities of the balls in a minimal atlas.
Let $M=M_1\times\cdots\times M_r$ be a product of irreducible Hermitian
symmetric spaces of compact type (HSSCT), with $r\ge1$. On $M_i$ let
$\omega_{\FS,i}$ be the standard K\"ahler form for which a line in the
minimal homogeneous embedding has area $\pi$. Write $n_i=\dim_\C M_i$,
$D_i$ for the degree of that embedding, and $n=\sum_i n_i$. For weights
$c_i>0$ put $c_{\min}=\min_i c_i$ and
\[
 \omega_c=\sum_{i=1}^{r} c_i\,\pr_i^*\omega_{\FS,i},\qquad
 D_c=\frac{n!\,\vol(M,\omega_c)}{(\pi c_{\min})^n}
 =\binom n{n_1,\ldots,n_r}\prod_{i=1}^r
        \left(\frac{c_i}{c_{\min}}\right)^{n_i}D_i .
\]

\begin{theorem}\label{thm:weighted}
The manifold $(M,\omega_c)$ has a minimal symplectic atlas consisting of
\[
                 \max\{n+1,\lfloor D_c\rfloor+1\}
\]
balls, each of capacity $\pi c_{\min}=\cG(M,\omega_c)$.
\end{theorem}

Every K\"ahler form $\omega$ on $M$ is cohomologous to one of the
$\omega_c$, and $(M,\omega)$ is then symplectomorphic to $(M,\omega_c)$
by Moser's theorem. For example, on $\CP^1\times\CP^2$ with weights $(t,1)$, $t\ge1$,
we have $D_c=3t$ and $\SB=\lfloor 3t\rfloor+1$.

For the standard form
$\omega_{\FS}=\sum_i\pr_i^*\omega_{\FS,i}$, the class
$h=[\omega_{\FS}/\pi]$ is the hyperplane class of the Segre embedding of
the minimally embedded factors. Thus $D=\int_M h^n$ is an integer.

\begin{corollary}\label{thm:main}
For a Hermitian symmetric space of compact type with its standard form,
\[
              \SB(M,\omega_{\FS})=\max\{n+1,D+1\}.
\]
Every ball of a minimal atlas can be chosen to have capacity $\pi$.
\end{corollary}

\begin{table}[H]
\centering\small
\textbf{Explicit values of the symplectic ball covering number}\par\smallskip
\setlength{\tabcolsep}{3pt}
\renewcommand{\arraystretch}{1.12}
\begin{tabular*}{\linewidth}{@{\extracolsep{\fill}}lcccc@{}}
\toprule
Space $M$ & Cartan type & $n$ & $D$ & $\SB$\\
\midrule
$\CP^n$, $n\ge1$ & $\mathrm I_{1,n+1}$ & $n$ & $1$ & $n+1$\\
$\Gr(2,5)$ & $\mathrm I_{2,5}$ & $6$ & $5$ & $n+1$\\
Other $\Gr(k,k+\ell)$ & $\mathrm I_{k,k+\ell}$ & $k\ell$ &
$n!\prod_{j=0}^{k-1}\frac{j!}{(\ell+j)!}$ & $D+1$\\
$\operatorname{OGr}^{+}(s,2s)$, $s\ge5$ & $\mathrm{II}_s$ & $s(s-1)/2$ & $n!/P_{s-1}$ & $D+1$\\
$\operatorname{LG}(s,2s)$, $s\ge3$ & $\mathrm{III}_s$ & $s(s+1)/2$ & $2^{s(s-1)/2}n!/P_s$ & $D+1$\\
$Q^n$, $n\ge3$ & $\mathrm{IV}_n$ & $n$ & $2$ & $n+1$\\
$E_6/P_1$ & $\mathrm{EIII}$ & $16$ & $78$ & $D+1$\\
$E_7/P_7$ & $\mathrm{EVII}$ & $27$ & $13110$ & $D+1$\\
\addlinespace
$\CP^1\times\CP^m$, $m\ge1$ & $\mathrm I_{1,2}\times\mathrm I_{1,m+1}$ & $m+1$ & $m+1$ & $n+1$\\
Other products $\prod_{i=1}^r M_i$ & $\prod_i T_i$ & $\sum_i n_i$ &
$n!\prod_{i=1}^r\frac{D_i}{n_i!}$ & $D+1$\\
\bottomrule
\end{tabular*}
\par\smallskip
\begin{minipage}{\linewidth}\footnotesize
The form is $\omega_{\FS}$. Here $n=\dim_{\C}M$, $D$ is the projective degree, and
$P_s=\prod_{0\le a<b\le s}(a+b)$. In this table, up to Grassmannian duality, the other Grassmannians have
either $k=2$ and $\ell\ge4$, or $3\le k\le\ell$.
The case $m=1$ is $Q^2\simeq\CP^1\times\CP^1$.
For products, $r\ge2$, and $n_i$ and $D_i$ are the dimensions and degrees of the irreducible factors.
The Cartan types in the three introductory tables refer to the displayed models,
with the notation of~\cite{MossaPlacini2015MinimalSymplecticAtlases} for the classical families.
For products we list the types of the irreducible factors and write
$T_i$ for the type of $M_i$. Low-rank isomorphisms are listed in
Section~\ref{sec:degrees}.
\end{minipage}
\end{table}

\subsection*{Previous results and new cases}
Rudyak and Schlenk computed the covering number for projective spaces
and for ordinary Grassmannians above the volume threshold
\cite[Corollaries~5.8 and~5.10]{RudyakSchlenk2007MinimalAtlasesSymplectic}.
For the standard form on an HSSCT, the Gromov width is $\pi$ by
Loi, Mossa and Zuddas~\cite{LoiMossaZuddas2015SymplecticCapacitiesHermitian}.
Using this width and the theorem of Rudyak and Schlenk, the authors proved
that $\SB=D+1$ for $D\ge2n$~\cite[Theorem~1 and Corollaries~2--3]{MossaPlacini2015MinimalSymplecticAtlases}.
Tables~\ref{tab:irreducible} and~\ref{tab:products} record the sources
of the values for the standard form.

For the exceptional symmetric spaces, the earlier criterion applies with
the degrees reported by Spacek and Wang~\cite[proof of Proposition~5.6]{SpacekWang2023TowardsLandauGinzburg}.
For the Lagrangian Grassmannians, \cite[Corollary~2]{MossaPlacini2015MinimalSymplecticAtlases}
states the result for $s\ge5$. Hiller's degree formula
\cite[Corollary~5.3]{Hiller1982CombinatoricsIntersectionsSchubert} gives
$D=16$ for $\operatorname{LG}(3,6)$ and $D=768$ for
$\operatorname{LG}(4,8)$, so the criterion also gives the values $17$ and $769$.

Below the threshold we obtain exact values for the quadrics $Q^n$,
$n\ge2$, for $\Gr(2,5)$ and for the spinor variety
$\operatorname{OGr}^{+}(5,10)$. We also settle the product cases
$\CP^1\times\CP^m$ and $\CP^2\times\CP^2$ left open in
\cite[Corollary~3]{MossaPlacini2015MinimalSymplecticAtlases}.
For $\Gr(2,6)$, Rudyak and Schlenk stated the value fifteen
\cite[Corollary~5.10(1)]{RudyakSchlenk2007MinimalAtlasesSymplectic}.
The second author exhibited a point outside the fifteen coordinate balls
used in that argument~\cite[Proposition~3.12]{Placini2014MastersThesisMinimalSymplecticAtlases}.
The construction of Section~\ref{sec:grids} gives a cover by fifteen balls.

On $\CP^1\times\CP^1$, let $\mu\ge1$ be the ratio of the larger factor
area to the smaller one. Rudyak and Schlenk obtained the value
$\lfloor2\mu\rfloor+1$ for $\mu\ge2$, the possibilities $4,5$ for
$3/2\le\mu<2$, and the possibilities $3,4,5$ for $1\le\mu<3/2$
\cite[Corollary~5.4]{RudyakSchlenk2007MinimalAtlasesSymplectic}.
For equal areas, Schlenk's upper bound of four was recorded in
\cite[Remark~5]{MossaPlacini2015MinimalSymplecticAtlases}. We obtain
$\SB=\lfloor2\mu\rfloor+1$ for every $\mu\ge1$. Proposition~\ref{prop:quadric}
gives three balls throughout $1\le\mu<3/2$. The open-cell construction
gives four throughout $3/2\le\mu<2$.

For $D_c\ge2n$, Rudyak and Schlenk already obtain a minimal cover
by equal balls \cite[Theorem~3.1 and Corollary~3.2]{RudyakSchlenk2007MinimalAtlasesSymplectic}.
Their proof uses images of a single sufficiently large ball under
symplectomorphisms of $M$
\cite[proof of Theorem~2.1]{RudyakSchlenk2007MinimalAtlasesSymplectic}.
In an HSSCT this ball can be taken concentric in an embedded ball of
maximal capacity (Section~\ref{sec:geometry}). Enlarging its images then
gives maximal capacity in this range as well.
Theorem~\ref{thm:weighted} gives a minimal cover of the same capacity
also for $D_c<2n$.

\begin{table}[H]
\caption{Irreducible spaces with the primitive K\"ahler class.}\label{tab:irreducible}
\centering\small
\setlength{\tabcolsep}{3pt}
\renewcommand{\arraystretch}{1.16}
\begin{tabular*}{\linewidth}{@{\extracolsep{\fill}}lccccl@{}}
\toprule
Space & Cartan type & $n$ & $D$ & $\SB$ & Source\\
\midrule
$\CP^n$, $n\ge1$ & $\mathrm I_{1,n+1}$ & $n$ & $1$ & $n+1$ & \cite{RudyakSchlenk2007MinimalAtlasesSymplectic}\\
$\Gr(2,5)$ & $\mathrm I_{2,5}$ & $6$ & $5$ & $n+1$ & This paper\\
$\Gr(2,6)$ & $\mathrm I_{2,6}$ & $8$ & $14$ & $D+1$ & This paper$^{\mathrm b}$\\
Other $\Gr(k,k+\ell)$ & $\mathrm I_{k,k+\ell}$ & $k\ell$ & Eq.~\eqref{eq:degree-gr} & $D+1$ & \cite{RudyakSchlenk2007MinimalAtlasesSymplectic,MossaPlacini2015MinimalSymplecticAtlases}\\
$\operatorname{OGr}^{+}(5,10)$ & $\mathrm{II}_5$ & $10$ & $12$ & $D+1$ & This paper\\
$\operatorname{OGr}^{+}(s,2s)$, $s\ge6$ & $\mathrm{II}_s$ & $s(s-1)/2$ & Eq.~\eqref{eq:degree-spin} & $D+1$ & \cite{MossaPlacini2015MinimalSymplecticAtlases}\\
$\operatorname{LG}(3,6)$ & $\mathrm{III}_3$ & $6$ & $16$ & $D+1$ & Criterion$^{\mathrm a}$\\
$\operatorname{LG}(4,8)$ & $\mathrm{III}_4$ & $10$ & $768$ & $D+1$ & Criterion$^{\mathrm a}$\\
$\operatorname{LG}(s,2s)$, $s\ge5$ & $\mathrm{III}_s$ & $s(s+1)/2$ & Eq.~\eqref{eq:degree-lg} & $D+1$ & \cite{MossaPlacini2015MinimalSymplecticAtlases}\\
$Q^n$, $n\ge3$ & $\mathrm{IV}_n$ & $n$ & $2$ & $n+1$ & This paper\\
$E_6/P_1$ & $\mathrm{EIII}$ & $16$ & $78$ & $D+1$ & Criterion$^{\mathrm a}$\\
$E_7/P_7$ & $\mathrm{EVII}$ & $27$ & $13110$ & $D+1$ & Criterion$^{\mathrm a}$\\
\bottomrule
\end{tabular*}
\par\smallskip
\begin{minipage}{\linewidth}\footnotesize
Up to Grassmannian duality, the other Grassmannians have
either $k=2$ and $\ell\ge5$, or $3\le k\le\ell$. Low-rank isomorphisms are
listed in Section~\ref{sec:degrees}. The orthogonal Grassmannians are taken
in their half-spin embeddings.
\par\noindent$^{\mathrm a}$ These values are not stated in~\cite{MossaPlacini2015MinimalSymplecticAtlases}. They follow from the criterion
\cite[Theorem~1]{MossaPlacini2015MinimalSymplecticAtlases} and the degrees in Section~\ref{sec:degrees}.
\par\noindent$^{\mathrm b}$ The value was stated in
\cite[Corollary~5.10(1)]{RudyakSchlenk2007MinimalAtlasesSymplectic}. The coordinate balls used there do not cover the Grassmannian, as explained above.
\end{minipage}
\end{table}

\begin{table}[H]
\caption{Products with the sum of the normalized forms.}\label{tab:products}
\centering\small
\setlength{\tabcolsep}{3pt}
\renewcommand{\arraystretch}{1.16}
\begin{tabular*}{\linewidth}{@{\extracolsep{\fill}}lccccl@{}}
\toprule
Space & Cartan type & $n$ & $D$ & $\SB$ & Source\\
\midrule
$\CP^1\times\CP^1\simeq Q^2$ & $\mathrm I_{1,2}\times\mathrm I_{1,2}$ & $2$ & $2$ & $n+1$ & This paper\\
$\CP^1\times\CP^m$, $m\ge2$ & $\mathrm I_{1,2}\times\mathrm I_{1,m+1}$ & $m+1$ & $m+1$ & $n+1$ & This paper\\
$\CP^2\times\CP^2$ & $\mathrm I_{1,3}\times\mathrm I_{1,3}$ & $4$ & $6$ & $D+1$ & This paper\\
Other $\prod_{i=1}^r M_i$ & $\prod_i T_i$ & $\sum_i n_i$ & $\binom{n}{n_1,\dots,n_r}\prod_i D_i$ & $D+1$ & \cite{MossaPlacini2015MinimalSymplecticAtlases}\\
\bottomrule
\end{tabular*}
\par\smallskip
\begin{minipage}{\linewidth}\footnotesize
Here $r\ge2$, and $n_i$ and $D_i$ are the complex dimension and the degree
of the irreducible factor $M_i$.
\end{minipage}
\end{table}

\subsection*{Proof strategy}
The following proposition isolates the spaces for which the
Rudyak--Schlenk threshold can fail. The notation for the classical
families is that of Cartan's classification. In particular
$\operatorname{OGr}^{+}(s,2s)$ is one component of the Grassmannian of
maximal isotropic subspaces for a symmetric form, and
$\operatorname{LG}(s,2s)$ is the Lagrangian Grassmannian for an
alternating form. We use Bourbaki's numbering for $E_6/P_1$ and $E_7/P_7$.

\begin{proposition}\label{prop:below-threshold}
Let $M$ and $\omega$ be as in Theorem~\ref{thm:flags}. Then
$\Gamma(M,\omega)\ge2n+1$, and hence $\SB(M,\omega)=\Gamma(M,\omega)$,
unless $M$ is biholomorphic to one of the spaces
\[
\begin{gathered}
 \CP^n,\qquad Q^n\ (n\ge3),\qquad \Gr(2,5),\qquad \Gr(2,6),\qquad
 \operatorname{OGr}^{+}(5,10),\\
 \CP^1\times\CP^m\ (m\ge1),\qquad \CP^2\times\CP^2 .
\end{gathered}
\]
\end{proposition}

In Section~\ref{sec:degrees} the Weyl dimension formula expresses the
volume as a polynomial in the areas of the simple Schubert curves.
Its coefficients give a common degree estimate for products and for
flags with several marked nodes. The single-node cases complete the
classification. In Section~\ref{subsec:flag-width} a Schubert line of least
area bounds the Gromov width from both sides: from below through a
K\"ahler form on the blow-up at one of its points, and from above as a
minimal rational curve. Together these calculations put every space
outside the list in the range of the covering theorem of Rudyak and
Schlenk.
Each space in the list is a Hermitian symmetric space or a product of
such spaces, so Theorem~\ref{thm:weighted} gives the remaining
covering numbers.

There are two constructions for Theorem~\ref{thm:weighted}. For the
quadric surface with area ratio less than $3/2$, Section~\ref{sec:quadrics}
uses product disk charts. The slices of a ball over the second sphere are
caps on the first. Two caps at opposite poles cover a fiber when their
areas sum to more than the area of that sphere. A Hamiltonian half-turn
exchanging the poles, applied to one ball over a specified part of the
base, gives the required opposite caps.

For the open-cell construction, symplectic duality identifies the
open Schubert cell with a bounded convex domain in $(\C^n,\om)$
containing a ball of maximal capacity
\cite{DiScalaLoi2008SymplecticDualitySymmetric,LoiMossaZuddas2015SymplecticCapacitiesHermitian}.
After rescaling, take this to be the unit ball $B$. Fix a closed round
ball $R\subset B$ and cover the lower-dimensional cells by balls
containing $R$. In Section~\ref{sec:grids} we move these balls and, when
necessary, additional copies of $B$ by Katok's Hamiltonian exchanges
of cubes~\cite{Katok1973ErgodicPerturbationsDegenerate}. The last
chart must contain $R$ and a compact subset of the common faces of the
grids. For faces of real dimension less than $n$ we use the isotopy
theorem of Biran and Cieliebak~\cite{BiranCieliebak2001SymplecticTopologySubcritical}.
In dimension $n$ the grid construction places each face in a symplectic
plane of real codimension two. Thickening it inside this plane allows us
to apply Gromov's relative theorem for symplectic embeddings
\cite[Theorem~3.1]{EliashbergOgawaYoshiyasu2021StabilizedConvexSymplectic}.
Section~\ref{sec:geometry} applies this construction to the weighted
products, including the quadric surface when $\mu\ge3/2$.

\section{Lower bounds and the volume criterion}\label{sec:bounds}

Write $v_n=\vol(B^{2n}(1))=\pi^n/n!$ for the volume of the Euclidean
unit ball. Its dilate $B^{2n}(r)$ has capacity $a=\pi r^2$ and volume
$a^n/n!$. The Gromov width $\cG(M,\omega)$ is the supremum
of the capacities of balls that embed symplectically in $M$.

Common rescaling preserves $\SB$. If $\varphi:B^{2n}(r)\to(M,\omega)$
is a symplectic chart, $z\mapsto\varphi(z/\sqrt c)$ on
$B^{2n}(\sqrt c\,r)$ has the same image for $c\omega$, $c>0$.
For the forms $\omega_c$ of the introduction we may therefore assume
$\min_i c_i=1$, and we do so from now on. Each factor has volume
$\vol(M_i,\omega_{\FS})=v_{n_i}\int_{M_i}h_i^{n_i}=D_iv_{n_i}$ for its
hyperplane class $h_i=[\omega_{\FS}/\pi]$, hence
\begin{equation}\label{eq:weighted-volume}
 \vol(M,\omega_c)=\prod_{i=1}^r\frac{(\pi c_i)^{n_i}D_i}{n_i!}=D_c\,v_n .
\end{equation}

\begin{proposition}[Rudyak--Schlenk]\label{prop:bounds}
For every closed connected symplectic manifold $(M,\omega)$ of dimension
$2n$, put $d=n!\vol(M,\omega)/\cG(M,\omega)^n$. Then
\[
  \SB(M,\omega)\ge\max\{n,\lfloor d\rfloor\}+1,
  \qquad \SB(M,\omega)=\lfloor d\rfloor+1\quad\text{if }d\ge2n .
\]
\end{proposition}
\begin{proof}
Rudyak and Schlenk bound $\SB$ below by
$\max\{B(M),\lfloor d\rfloor+1\}$, with equality if this maximum is at
least $2n+1$. Since $n+1\le B(M)\le2n+1$, both assertions follow
\cite[Theorem~1(i), (1) and (3)]{RudyakSchlenk2007MinimalAtlasesSymplectic}.
\end{proof}

Throughout we use the Hamiltonian convention $\iota_{X_H}\omega=dH$.

\subsection{Projective space}\label{subsec:projective}
The affine chart $w_0\ne0$ in $\CP^n$ is a symplectic unit ball via
\begin{equation}\label{eq:projective-ball}
 z\longmapsto [\,\sqrt{1-|z|^2}:z_1:\cdots:z_n\,],
 \qquad z\in B^{2n}(1).
\end{equation}
The inverse reads off the last $n$ coordinates of the unique unit
representative with $w_0$ real and positive. For the Hopf projection
$p:S^{2n+1}\to\CP^n$, one has
$p^*\omega_{\FS}=d\alpha$ with
$\alpha=\frac12\operatorname{Im}\sum_{j=0}^n\bar w_j\,dw_j$.
In the usual affine variables $\zeta_j=w_j/w_0$, the induced form is
$\frac i2\partial\bar\partial\log(1+|\zeta|^2)$, so a projective line
has area $\pi$. On the section in~\eqref{eq:projective-ball}, $w_0$ is
real and $\alpha$ pulls back to
$\frac12\sum_{j=1}^n(x_j\,dy_j-y_j\,dx_j)$. Its derivative is $\om$.
Permuting homogeneous coordinates gives the classical cover of $\CP^n$
by $n+1$ balls \cite[Corollary~5.8]{RudyakSchlenk2007MinimalAtlasesSymplectic}.
Proposition~\ref{prop:bounds} proves minimality.

\section{Projective degrees and the volume threshold}\label{sec:degrees}

We compute the volume from the positive coroots and determine the flag
manifolds whose degree is less than twice their complex dimension. This
is the threshold for applying Proposition~\ref{prop:bounds}.

\subsection{Flag manifolds and invariant K\"ahler forms}\label{subsec:flag-setup}
Passing to the simply connected cover of the semisimple group does
not change its flag manifolds. We therefore take $G$ to be simply
connected, and omit any simple factor contained in $P$. The flag
manifold is the product of the quotients of the remaining factors.
Fix a maximal compact subgroup of $G$, and write $s$ for the rank of $G$. A form on a flag manifold of $G$
is called \emph{invariant} if it is invariant under this subgroup. Fix a
system of simple roots, numbered $1,\ldots,s$, with fundamental weights
$\varpi_1,\ldots,\varpi_s$, and let $\rho=\sum_i\varpi_i$. We write
$\langle\lambda,\beta\rangle$ for the pairing of a weight $\lambda$
with a coroot $\beta$. For a nonempty set
$I$ of indices let $P_I$ be the parabolic subgroup which contains the
Borel subgroup of the positive roots and whose Lie algebra contains the
root space of the negative of the $i$th simple root exactly for
$i\notin I$. We write $P_j=P_{\{j\}}$ for the maximal parabolic subgroups,
as for $E_6/P_1$ and $E_7/P_7$ in the Introduction. Every flag
manifold of $G$ is some $M=G/P_I$. Put $o=eP_I$,
$\lambda_0=\sum_{i\in I}\varpi_i$ and $n=\dim_{\C}M$. Then $n$ is the
number of positive coroots $\beta$ with $\langle\lambda_0,\beta\rangle>0$.

We number the simple roots as in Bourbaki's tables. Within each simple factor of classical
type the nodes are numbered along the Dynkin diagram, with the short
root last in type $B_s$, the long root last in type $C_s$, and the two
branch nodes last in type $D_s$. In type $E_s$ node $2$ is attached to
node $4$ of the chain $1,3,4,\ldots,s$. In type $F_4$ the first two
simple roots are long, and in type $G_2$ the first simple root is short.
We regard $B_2$ as $C_2$ and take $s\ge3$ in type $B_s$ and $s\ge4$ in
type $D_s$.

For $i\in I$ let $V_{\varpi_i}$ be the irreducible representation with
highest weight $\varpi_i$. The orbit of the highest weight line in
$\mathbb P(V_{\varpi_i})$ is $G/P_i$. Let $\omega_{\FS}$ be the
restriction to $G/P_i$ of the Fubini--Study form of an invariant
Hermitian norm, for which a projective line has area $\pi$, and let
$\pr_i\colon G/P_I\to G/P_i$ be the projection. The product of the maps
$\pr_i$ is an embedding. For $\lambda=\sum_{i\in I}c_i\varpi_i$ with all
$c_i>0$ put
\begin{equation}\label{eq:omega-lambda}
 \omega_\lambda=\sum_{i\in I}c_i\,\pr_i^*\omega_{\FS}.
\end{equation}
These forms are invariant and K\"ahler.
Let $\Sigma_i\subset M$ be the closure of the orbit of $o$ under the
root subgroup for the negative $i$th simple root. It is a projective line
in the fundamental embedding of its image. The
map $\pr_i$ sends $\Sigma_i$ isomorphically onto a line of
$\mathbb P(V_{\varpi_i})$, and $\pr_j$ is constant on $\Sigma_i$ for
$j\ne i$. So $\Sigma_i$ has area $\pi c_i$ for $\omega_\lambda$. Write $h_i=[\pr_i^*\omega_{\FS}]/\pi$. The simple Schubert curves
are the closures of the one-dimensional Schubert cells. The Schubert
cells of the full flag manifold of $G$ are complex affine spaces
\cite[Proposition~8.5.1]{Springer1998BOOKLinearAlgebraicGroups}, and
those of $M$ are isomorphic images of such cells
\cite[\S1.2]{Brion2005InCollectionLecturesGeometryFlag}. So these curves give an
integral basis of $H_2(M;\mathbb Z)$. As $h_i\cdot\Sigma_j=\delta_{ij}$,
the $h_i$ give the dual integral basis and $|I|$ is the Picard number.
The class $H=\sum_{i\in I}h_i$ is very ample by the product of the
fundamental embeddings followed by the Segre embedding. Every K\"ahler
form gives positive area to each $\Sigma_i$, so its class is the
class of exactly one $\omega_\lambda$. Two cohomologous K\"ahler forms
on $M$ are joined by a segment of cohomologous K\"ahler forms and are
therefore symplectomorphic by Moser's theorem.

\subsection{The Gromov width}\label{subsec:flag-width}
\begin{proposition}\label{prop:flag-width}
For a K\"ahler form $\omega$ on $M$, write
$\alpha=[\omega]/\pi=\sum_{i\in I}c_i h_i$ and $c=\min_i c_i$. Then
\begin{equation}\label{eq:width-flags}
                    \cG(M,\omega)=\pi c.
\end{equation}
\end{proposition}
\begin{proof}
Let $L$ be a simple Schubert curve of least area and $x\in L$.
It is a line for the very ample class $H$.

\emph{Lower bound.} For $n=1$ the width is the area of $M=\CP^1$, which
is $\pi c$. Let $n\ge2$ and let ${b:\widetilde M\to M}$ be the blow-up at
$x$, with exceptional divisor $E\simeq\mathbb P(T_xM)$ of class
$e\in H^2(\widetilde M;\R)$. In the embedding defined by $H$, the
projection from $x$ extends to a holomorphic map on $\widetilde M$
which embeds $E$ linearly. The pullback $\theta$ by this map of the
Fubini--Study form with lines of area $\pi$ is a closed semipositive
$(1,1)$-form of class $\pi(b^*H-e)$ which is positive on $TE$. For
$0<t<c$ the form $\beta_t=\sum_{i\in I}(c_i-t)\pr_i^*\omega_{\FS}$ is
K\"ahler on $M$, so $b^*\beta_t$ is semipositive, with kernel $TE$
along $E$ and zero elsewhere. Hence $b^*\beta_t+t\theta$ is a K\"ahler
form on $\widetilde M$. Its class is
\[
 \pi\,b^*(\alpha-tH)+\pi t\,(b^*H-e)=b^*[\omega]-\pi t\,e .
\]
By \cite[Corollary~2.1.D and Remark~2.1.E]{McDuffPolterovich1994SymplecticPackingsGeometry},
$(M,\omega)$ contains a symplectic ball of capacity $\pi t$. Letting
$t\to c$ gives $\cG(M,\omega)\ge\pi c$.

\emph{Upper bound.} The translates of $L$ cover $M$, since $G$ is
transitive. As $G$ is connected, these lines lie in one irreducible
component of the variety of lines containing $L$. This component is
projective, and the lines through a point form a closed subset. Its
normalization thus gives a minimal covering family in the sense of
\cite[\S2.2]{BonalaCupitFoutou2024GromovWidthToric}, and
\cite[Theorem~1.1]{BonalaCupitFoutou2024GromovWidthToric} gives
$\cG(M,\omega)\le\int_L\omega=\pi c$.
\end{proof}

For a simple group, $(M,\omega_\lambda/\pi)$ is symplectomorphic to the
coadjoint orbit of the compact form through $\lambda$ with its
Kostant--Kirillov--Souriau form, normalized as in
\cite[Remark~5.5]{CaviedesCastro2016GromovWidthOrbits}.
In these terms~\eqref{eq:width-flags} is the conjectured formula for the Gromov
width of coadjoint orbits
\cite[(1.1)]{FangLittelmannPabiniak2018SimplicesNewtonOkounkov}. For
regular orbits the conjecture is attributed to Karshon and Tolman in
\cite[p.~6]{AlekseevHoffmanLaneLi2023ActionAngleCoordinates}.
Caviedes Castro proved the upper bound
\cite[Theorem~8.2]{CaviedesCastro2016GromovWidthOrbits}.
The lower bound was known for weights proportional to rational weights
\cite[Theorem~1.1]{FangLittelmannPabiniak2018SimplicesNewtonOkounkov}
and for full flags
\cite[Theorem~1.3]{AlekseevHoffmanLaneLi2023ActionAngleCoordinates}.

\subsection{Volume and degree}\label{subsec:flag-degree}
One polynomial gives both the volume of a K\"ahler class and the degree
of the homogeneous embedding. Write $m_i(\beta)$ for the coefficient
of a positive coroot $\beta$ at the $i$th simple coroot. Then
\begin{equation}\label{eq:flag-degree}
 p(t)=\int_M\Bigl(\sum_{i\in I}t_i h_i\Bigr)^n
     =n!\prod_{\langle\lambda_0,\beta\rangle>0}
         \frac{\sum_{i\in I}m_i(\beta)t_i}{\langle\rho,\beta\rangle}.
\end{equation}
Indeed, for positive integral $t_i$ the class is $c_1(L)$ for the ample
line bundle of weight $\nu=\sum_i t_i\varpi_i$. By Borel--Weil and the
Weyl dimension formula, $\dim H^0(M,L^d)$ is the product over all
positive coroots of $1+d\langle\nu,\beta\rangle/\langle\rho,\beta\rangle$
\cite[\S24.1]{FultonHarris1991BOOKRepresentationTheoryCourse}.
Exactly $n$ factors depend on $d$. Their leading coefficients give
$p(t)/n!$ by the Hilbert polynomial. This proves~\eqref{eq:flag-degree}
for all $t_i$ by polynomial identity.

At $t_i=1$ the class is $H$, so $D(M)=p(1,\ldots,1)$ is the degree in
$\mathbb P(V_{\lambda_0})$. For $\omega_\lambda$ the volume is
$\pi^n p((c_i))/n!$. Dividing by the volume of a ball of capacity
$\pi c$, where $c=\min_i c_i$, gives
$D_\lambda=p((c_i/c)_{i\in I})$.

\subsection{Flags with at least two marked nodes}\label{subsec:picard-threshold}
Each marked simple coroot
contributes a factor $t_i$. Thus every monomial occurring in $p$ has positive
exponent at every marked node. For exponents $(p_i)$ its coefficient is
\[
             \frac{n!}{\prod_i p_i!}\int_M\prod_i h_i^{p_i}.
\]
The coefficient is positive by the Weyl product, so the intersection number
in this expression is a positive integer. In particular
\begin{equation}\label{eq:weighted-degree-bound}
 D_\lambda=p\bigl((c_i/c)_{i\in I}\bigr)\ge p(1,\ldots,1)=D(M),
\end{equation}
with equality precisely when all coefficients are equal.

For a product $M=\prod_{j=1}^r M_j$ with factor dimensions $n_j$ and
degrees $D_j$ in their respective embeddings, the expansion of the Segre
hyperplane class gives
\begin{equation}\label{eq:degree-product}
                 D(M)=\binom n{n_1,\ldots,n_r}\prod_{j=1}^rD_j,
                 \qquad n=\sum_{j=1}^r n_j .
\end{equation}
For two factors this is the formula of
\cite[\S2.3]{MossaPlacini2015MinimalSymplecticAtlases}.

\begin{proposition}\label{prop:picard-threshold}
Suppose that $|I|\ge2$. Then $D(M)<2n$ precisely for
$\CP^1\times\CP^m$, $m\ge1$, and $\CP^2\times\CP^2$.
\end{proposition}
\begin{proof}
Suppose first that the marked nodes lie in one simple factor. The
highest coroot of this factor has full support, so its linear factor
in $p$ has at least two terms. Their products with any one monomial
from the remaining factors give two distinct monomials of $p$.
Each has coefficient at least $n$. Indeed, all its exponents are
positive, so its multinomial coefficient is at least $\binom na\ge n$,
where $a$ is any one of the exponents. Thus $D(M)=p(1,\ldots,1)\ge2n$.

Otherwise split the simple factors with marked nodes into two nonempty
groups, and write $M=X\times Y$ with dimensions $a\le b$ and $a+b=n$.
By~\eqref{eq:degree-product}, $D(M)=\binom na D(X)D(Y)$. Since
$\binom na\ge n$, the inequality $D(M)<2n$ forces $D(X)=D(Y)=1$.
A projective variety of degree one is a linear space in its span, so
$M=\CP^a\times\CP^b$. For $a=1$ the degree is $n$, and for $a=b=2$
it is $6<8$. In every other case $n\ge5$ and
$\binom na\ge\binom n2\ge2n$, with equality only for $(a,b)=(2,3)$.

\end{proof}

\subsection{The primitive degrees}\label{subsec:primitive-degrees}
An irreducible HSSCT is a flag manifold $G/P_j$ of a simple group with
one index $j$. Its form $\omega_{\FS}$ of the Introduction is the form
$\omega_{\varpi_j}$, and its degree is $D=D(G/P_j)$. In Cartan's
classification, types I--IV are ordinary Grassmannians, spinor
varieties, Lagrangian Grassmannians and quadrics, respectively. The two
exceptional spaces are of types EIII and EVII
\cite[Chapter~X]{Helgason2001BOOKDifferentialGeometryLie}. We
evaluate~\eqref{eq:flag-degree} for these spaces in the usual
coordinates of the classical root systems.

Projective space has degree one, and a smooth quadric $Q^n$, $n\ge3$,
has degree two. The Grassmannian of $k$-planes in $\C^{k+\ell}$ belongs
to the $k$th node of type $A_{k+\ell-1}$. The coroots $\beta$ with
$\langle\varpi_k,\beta\rangle>0$ are the $n=k\ell$ vectors $e_i-e_j$
with $i\le k<j$. For them $\langle\varpi_k,\beta\rangle=1$ and
$\langle\rho,\beta\rangle=j-i$. For fixed $i$ the numbers $j-i$ have
product $(k+\ell-i)!/(k-i)!$, so
\begin{equation}\label{eq:degree-gr}
 D\bigl(\Gr(k,k+\ell)\bigr)=n!\prod_{j=0}^{k-1}\frac{j!}{(\ell+j)!}.
\end{equation}
This is the Pl\"ucker formula
\cite[(51)]{RudyakSchlenk2007MinimalAtlasesSymplectic}.

Write $S_s=\operatorname{OGr}^{+}(s,2s)$ for a component of the maximal
orthogonal Grassmannian. Its half-spin embedding has primitive
hyperplane class $h$, while the Pl\"ucker class is $2h$. It belongs to
the last node of the root system of the vectors $\pm e_i\pm e_j$ in
$\R^s$. Here $n=s(s-1)/2$, and the coroots $\beta$ with
$\langle\varpi_s,\beta\rangle>0$ are the vectors $e_i+e_j$ with $i<j$.
For them $\langle\varpi_s,\beta\rangle=1$ and
$\langle\rho,\beta\rangle=(s-i)+(s-j)$. Hence
\begin{equation}\label{eq:degree-spin}
 D(S_s)=\frac{n!}{\displaystyle\prod_{0\le a<b\le s-1}(a+b)},
\end{equation}
in agreement with the type~II formula of
\cite[\S2.2]{MossaPlacini2015MinimalSymplecticAtlases}. The factors at
fixed $b$ have product $(2b-1)!/(b-1)!$.

The Lagrangian Grassmannian $\operatorname{LG}(s,2s)$ parametrizes
maximal isotropic subspaces for a nondegenerate alternating form on
$\C^{2s}$. Its Pl\"ucker class is primitive, and it belongs to the last
node of type $C_s$. Let $N=s(s+1)/2$ be its complex dimension. Here
$\varpi_s=e_1+\cdots+e_s$ and $\rho=(s,s-1,\ldots,1)$, and the coroots
$\beta$ with $\langle\varpi_s,\beta\rangle>0$ are the $N$ vectors $e_i$
and $e_i+e_j$ with $i<j$. For $e_i$ the pairings with $\varpi_s$ and
$\rho$ are $1$ and $s+1-i$, and for $e_i+e_j$ they are $2$ and
$2s+2-i-j$. Hence
\begin{equation}\label{eq:degree-lg}
 D\bigl(\operatorname{LG}(s,2s)\bigr)
 =2^{\binom{s}{2}}D(S_{s+1})
 =\frac{2^{\binom{s}{2}}N!}{\displaystyle\prod_{0\le a<b\le s}(a+b)}.
\end{equation}
Indeed, $s+1-i$ runs through the terms with $a=0$, and
$2s+2-i-j=a+b$ for $a=s+1-j$, $b=s+1-i$. This is Hiller's degree
formula~\cite[Corollary~5.3]{Hiller1982CombinatoricsIntersectionsSchubert}.
The factor $2^{\binom{s}{2}}$ is missing from the type~III formula in
\cite[\S2.2]{MossaPlacini2015MinimalSymplecticAtlases}.
In particular $D(\operatorname{LG}(3,6))=2^3D(S_4)=16$. Its dimension
is six, so Proposition~\ref{prop:bounds} gives $17$ balls.

For the Cayley plane $E_6/P_1\simeq E_6/P_6$ and the Freudenthal
variety $E_7/P_7$, formula~\eqref{eq:flag-degree} gives the pairs
$(n,D)=(16,78)$ and $(27,13110)$, respectively. They agree with
\cite[proof of Proposition~5.6]{SpacekWang2023TowardsLandauGinzburg}.

\subsection{Irreducible symmetric spaces below the threshold}\label{subsec:classification}
Put $R(X)=D(X)/\dim_{\C}X$. Dividing consecutive terms in
\eqref{eq:degree-gr} and~\eqref{eq:degree-spin} gives
\[
\begin{aligned}
 \frac{R(\Gr(k,k+\ell+1))}{R(\Gr(k,k+\ell))}
 &=\prod_{j=0}^{k-1}\frac{n+j}{\ell+1+j}
 &&(n=k\ell,\ k,\ell\ge2),\\
 \frac{R(S_{s+1})}{R(S_s)}
 &=\prod_{j=0}^{s-1}\frac{n+j}{s+j}
 &&(n=s(s-1)/2,\ s\ge3).
\end{aligned}
\]
Every displayed factor is at least one. Grassmannian duality
interchanges $k$ and $\ell$, so for $3\le k\le\ell$ one has
$R(\Gr(k,k+\ell))\ge R(\Gr(3,6))=14/3>2$.
For $k=2$, the successive degrees at $\ell=2,3,4,5$ are
$2,5,14,42$ in dimensions $4,6,8,10$. Thus $D\ge2n$ from $\ell=5$.

The degrees of $S_3,S_4,S_5,S_6$ are $1,2,12,286$ in dimensions
$3,6,10,15$. The criterion applies from $s=6$.
For $s\ge3$, \eqref{eq:degree-lg} gives
$R(\operatorname{LG}(s,2s))\ge 8R(S_4)=8/3>2$.
In low rank $\Gr(2,4)\simeq Q^4$. The spinor varieties $S_2,S_3,S_4$
are $\CP^1,\CP^3,Q^6$, and the first two Lagrangian Grassmannians
are $\CP^1,Q^3$. These identifications preserve the primitive
hyperplane classes. With this convention $Q^1\simeq\CP^1$
has degree one, and $Q^2$ is a product. Hence the irreducible HSSCT
with $D<2n$ are precisely
\[
          \CP^n,\qquad Q^n\ (n\ge3),\qquad
          \Gr(2,5),\qquad \Gr(2,6),\qquad S_5 .
\]

\subsection{The remaining maximal parabolics}\label{subsec:flag-nonsymmetric}
For a maximal parabolic, the inequality~\eqref{eq:weighted-degree-bound}
is an equality because there is only one coefficient. We complete the
classification by checking the maximal parabolics outside the symmetric
families.

\begin{lemma}\label{lem:flag-codimension}
In the minimal homogeneous embedding one has
$D(M)\ge\dim V_{\lambda_0}-n$.
\end{lemma}
\begin{proof}
An irreducible subvariety of dimension $n$ in $\mathbb P^N$ which spans
$\mathbb P^N$ has degree at least $N-n+1$
\cite[Chapter~1, Section~3]{GriffithsHarris1994BOOKPrinciplesAlgebraicGeometry}.
The orbit $M$ spans $\mathbb P(V_{\lambda_0})$ because $V_{\lambda_0}$
is irreducible.
\end{proof}

\begin{proposition}\label{prop:flag-threshold}
Let $G$ be simple and $P_j$ a maximal parabolic subgroup.
If $M=G/P_j$ is not biholomorphic to an irreducible HSSCT, then $D(M)\ge2n$.
\end{proposition}
\begin{proof}
By assumption $G/P_j$ is not an
irreducible HSSCT for the group $G$. Three further families are
Hermitian symmetric for a larger group, and they are excluded as well.
The last node of $B_s$ gives the spinor variety
$S_{s+1}=\operatorname{OGr}^{+}(s+1,2s+2)$ in its half-spin embedding,
the first node of $C_s$ gives $\CP^{2s-1}$ in $\mathbb P(\C^{2s})$, and
the first node of $G_2$ gives $Q^5$ in $\mathbb P(\C^7)$.
The remaining classical spaces are the
Grassmannians $\operatorname{OGr}(j,N)$ and $\operatorname{SGr}(j,2s)$ of
$j$-planes which are isotropic for a nondegenerate symmetric form on
$\C^N$ or a nondegenerate alternating form on $\C^{2s}$.

In the orthogonal case $2\le j\le\lfloor(N-3)/2\rfloor$ (nodes
$2,\ldots,s-1$ of $B_s$ and $2,\ldots,s-2$ of $D_s$). In the
symplectic case $N=2s$ and $2\le j\le s-1$ (type $C_s$).
Their complex dimensions are $j(2N-3j-1)/2$ and $j(2N-3j+1)/2$.
The dimensions of the two fundamental representations are
$\binom Nj$ and $\binom Nj-\binom N{j-2}$
\cite[Theorems~17.5, 19.2 and 19.14]{FultonHarris1991BOOKRepresentationTheoryCourse}.

Suppose first that $j\ge3$. In both ranges $\binom Nj\ge\binom N3$
and $N-2j+2\ge3$. Since $N-j+2\le N-1$ and $N-j+1\le N-2$,
\[
 \dim V_{\varpi_j}\ge\binom Nj-\binom N{j-2}
 =\binom Nj\frac{(N-2j+2)(N+1)}{(N-j+2)(N-j+1)}
 \ge\binom N3\frac{3(N+1)}{(N-1)(N-2)}
 =\binom{N+1}2 .
\]
This last number is at least $3n$ in both cases, since
\[
 \binom{N+1}2-3\,\frac{j(2N-3j+1)}2
 =\frac{(N-3j)(N-3j+1)}2\ge0 .
\]
Lemma~\ref{lem:flag-codimension} gives $D\ge2n$.

For orthogonal $2$-planes the same lemma applies, since
$\binom N2-3n=(N-6)(N-7)/2\ge0$. The symplectic $2$-planes form a
hyperplane section of $\Gr(2,N)$ in its Pl\"ucker embedding and thus
have the same degree. For even $N\ge8$ the Grassmannian already has
degree at least twice its dimension by Section~\ref{subsec:classification}.
For $N=6$ the section has degree $14$ and dimension $7$.

For the exceptional groups we apply the same codimension bound.
In Table~\ref{tab:exceptional}, $J$ lists the nodes under consideration
and $n_j=\dim_{\C}G/P_j$. To compute the last column, write
$m_j(\beta)$ for the coefficient of the $j$th simple coroot in a
positive coroot $\beta$. Then $n_j$ counts the $\beta$ with
$m_j(\beta)>0$, and Weyl's dimension formula gives
\[
 \dim V_{\varpi_j}
 =\prod_{\beta>0}
    \left(1+\frac{m_j(\beta)}{\langle\rho,\beta\rangle}\right).
\]
Every entry in the last column is positive. Thus
Lemma~\ref{lem:flag-codimension} gives $D(G/P_j)\ge2n_j$ for these nodes.
The two remaining nonsymmetric spaces, $G_2/P_2$ and $F_4/P_4$, have
$(n,D)=(5,18)$ and $(15,78)$ by~\eqref{eq:flag-degree}.
The symmetric spaces are $G_2/P_1=Q^5$, with $(n,D)=(5,2)$,
the Cayley plane $E_6/P_1\simeq E_6/P_6$, with $(16,78)$, and the
Freudenthal variety $E_7/P_7$, with $(27,13110)$.
\end{proof}

\begin{table}[H]
\caption{The codimension bound for exceptional maximal parabolics.
The third column gives a node attaining the minimum.}\label{tab:exceptional}
\centering\small
\begin{tabular}{@{}lccc@{}}
\toprule
Type & $J$ & Node & $\min_{j\in J}(\dim V_{\varpi_j}-3n_j)$\\
\midrule
$F_4$ & $1,2,3$ & $1$ & $7$\\
$E_6$ & $2,3,4,5$ & $2$ & $15$\\
$E_7$ & $1,\ldots,6$ & $1$ & $34$\\
$E_8$ & $1,\ldots,8$ & $8$ & $77$\\
\bottomrule
\end{tabular}
\end{table}

\subsection{Weighted forms}\label{subsec:weighted-threshold}
Let $M=\prod_iM_i$ carry the form $\omega_c$ with $\min_ic_i=1$. Then
\[
 D_c=\binom{n}{n_1,\ldots,n_r}\prod_{i=1}^r c_i^{n_i}D_i\ \ge\ D ,
\]
with equality only for $c=(1,\ldots,1)$. Hence $D_c<2n$ can occur only
for the spaces listed in Section~\ref{subsec:classification} and Proposition~\ref{prop:picard-threshold}, and for an irreducible space the weight plays
no role. For the two families of products,
\[
 D_c=(m+1)\,c_1c_2^{\,m}\quad\text{on }\CP^1\times\CP^m,
 \qquad
 D_c=6\,c_1^2c_2^2\quad\text{on }\CP^2\times\CP^2 .
\]
Thus $D_c<2n$ if and only if $c_1c_2^{\,m}<2$ in the first case and
$\max\{c_1,c_2\}<2/\sqrt3$ in the second. For $m=1$ this is the
condition $\max\{c_1,c_2\}<2$ on $\CP^1\times\CP^1$, where
$D_c=2\max\{c_1,c_2\}$.

\begin{proof}[Proof of Theorem~\ref{thm:flags} and Proposition~\ref{prop:below-threshold}]
By Proposition~\ref{prop:flag-width} the width is the least Schubert area
$a=\pi c$, and the volume ratio is $D_\lambda\ge D(M)$
by~\eqref{eq:weighted-degree-bound}. On any product of irreducible
HSSCT, including a single factor, the K\"ahler class is a positive
combination of the primitive classes of the factors. Moser's theorem
and Theorem~\ref{thm:weighted}, proved in Section~\ref{sec:geometry},
therefore give $\SB=\max\{n+1,\Gamma\}$ for every such product.

For every other flag, $D(M)\ge2n$ follows from
Proposition~\ref{prop:picard-threshold} for several marked nodes and from
Proposition~\ref{prop:flag-threshold} for a single node. Hence Proposition~\ref{prop:bounds}
gives $\SB=\Gamma=\lfloor D_\lambda\rfloor+1$ on all remaining flags.
This proves Theorem~\ref{thm:flags}. Within the symmetric spaces,
Section~\ref{subsec:classification} and Proposition~\ref{prop:picard-threshold}
give precisely the list with $D(M)<2n$. The volume criterion therefore
gives Proposition~\ref{prop:below-threshold}.
\end{proof}

For example, the variety of complete flags in $\C^3$ has $n=3$, and for
$\lambda=c_1\varpi_1+c_2\varpi_2$ one finds
\[
            D_\lambda=\frac{3c_1c_2(c_1+c_2)}{\min\{c_1,c_2\}^3}.
\]
Its covering number is $\lfloor D_\lambda\rfloor+1$, which is $7$ for
$c_1=c_2$. For its product with $\CP^1$, with the form
$\omega_\lambda\oplus c_3\,\omega_{\FS}$, one has $n=4$ and
\[
            D_\lambda=\frac{12\,c_1c_2(c_1+c_2)\,c_3}
                          {\min\{c_1,c_2,c_3\}^4},
\]
and the covering number is again $\lfloor D_\lambda\rfloor+1$. It is
$25$ for $c_1=c_2=c_3$.

\section{Three balls on the quadric surface}\label{sec:quadrics}

The Segre embedding identifies the quadric surface $Q^2$ with
$\CP^1\times\CP^1$. The pullback of $\omega_{\FS}$ is the sum of the
normalized forms, since the Fubini--Study potential of $u\otimes v$
is the sum of the two potentials. We treat this form and the weighted
forms with area ratio less than $3/2$ together.

\begin{proposition}\label{prop:quadric}
Give $F=\CP^1$ and $\Sigma=\CP^1$ the forms $\omega_{\FS}$ and
$\mu\omega_{\FS}$, respectively, where $1\le\mu<3/2$. Then
$F\times\Sigma$, with the sum of these forms, admits a cover by three
symplectic balls of capacity $\pi$. In particular its symplectic ball
covering number is three.
\end{proposition}
\begin{proof}
Put $D_s=\{\zeta\in\C:|\zeta|^2<s\}$, and write $|A|$ for the area
of $A\subset\Sigma$ divided by $\pi$. On $F$ use the height
\[
 h([w_0:w_1])=\frac{|w_1|^2}{|w_0|^2+|w_1|^2}.
\]
The two charts of~\eqref{eq:projective-ball} on $F$ have
$|z|^2=h$ and $|z|^2=1-h$. Call $h=0$ the north pole and $h=1$
the south pole. Given an area-preserving embedding $e:D_1\to\Sigma$,
put $f(e(\zeta))=1-|\zeta|^2$ and set $f=0$ off $e(D_1)$. Restrict
the product of either chart with $e$ to $|z|^2+|\zeta|^2<1$. This gives
a ball of capacity $\pi$ whose slice over $x\in\Sigma$ is either the
north cap $\{h<f(x)\}$ or the south cap $\{1-h<f(x)\}$. Two caps with
opposite poles cover $F$ if the sum of their sizes is greater than one.

\emph{Choosing a disk chart.}
Suppose the nested closed disks $\Delta_1\subset\cdots\subset\Delta_N$
have piecewise smooth boundary and $|\Delta_r|<a_r$, where
$0<a_1<\cdots<a_N<1$. Starting with the outermost disk, round the
corners of thin outer collars to obtain smooth disks $E_r$ with
$\Delta_r\subset\Int E_r$, $|E_r|<a_r$ and $E_r\subset\Int E_{r+1}$
for $r<N$. Choose a point $p\in\Int E_1$ and a point $q$ outside $E_N$.
Use polar coordinates $(t,\theta)$ on $\Sigma\setminus\{p,q\}$, with
$\theta\in\R/\mathbb Z$, in which the $\partial E_r$ are level circles
of $t$. Such coordinates are obtained by matching collars on successive
annuli, starting with $t=|z|^2$, $\theta=\arg z/(2\pi)$ in a Darboux
disk centered at $p$.

Replace $t$ by the normalized area $s$ enclosed on the side of $p$. As $t$ increases,
$s$ increases from $0$ to $\mu$.
The normalized area form now reads $\rho(s,\theta)\,ds\wedge d\theta$,
with $\int_0^1\rho(s,v)\,dv=1$ since the area between circles is the
difference of their $s$-values. Set $\vartheta=\int_0^\theta\rho(s,v)\,dv$
modulo $1$. Then $ds\wedge d\vartheta=\rho\,ds\wedge d\theta$. Since planar area
in these polar coordinates is $\pi\,ds\wedge d\vartheta$,
$\sqrt{s}\,e^{2\pi i\vartheta}$ is an area-preserving coordinate onto
$D_\mu$, equal to $z$ near $p$. Its inverse on $D_1$ gives $e:D_1\to\Sigma$, with
$\Delta_r\subset e(D_{a_r})$ since $|E_r|<a_r$.

\emph{One disk chart for the three balls.}
Use longitude $\varphi\in\R/3\mathbb Z$ and height $u\in[0,1]$ on
$\Sigma$, taking $u$ to be the height defined by the same formula as $h$.
The normalized area measure is $(\mu/3)\,d\varphi\,du$, and the
longitude circles collapse at $u=0,1$. Mark the meridians $-1,0,1$.
Choose $N\ge2$ with $2\mu/3<N/(N+1)$ and put
\[
 a_r=\frac r{N+1},\qquad
 J_{i,r}=\{\varphi:\operatorname{dist}(\varphi,i)\le r/N\},
 \qquad 1\le r\le N.
\]
For $0<\eta<1/(2N)$ set $I=[\eta,1-\eta]$, $C_-=\{u\le\eta\}$,
$C_+=\{u\ge1-\eta\}$ and
$Z=\{\operatorname{dist}(\varphi,0)\le\eta\}\times I$.

At the meridian $1$, take
$\Delta_r=(J_{1,r}\times I)\cup Z\cup C_-$, adding $C_+$ at level $N$.
These are nested closed disks. For $r<N$ two rectangles attach to
$C_-$ along disjoint arcs. At $r=N$ the two longitude intervals overlap
and their union has length $2+\eta<3$, so a single band joins the
two polar caps. Since
$|\Delta_r|\le 2\mu r/(3N)+3\mu\eta$, decreasing $\eta$ gives
$|\Delta_r|<a_r$ at every level. Choose a disk chart $e$ as above,
with $\Delta_r\subset e(D_{a_r})$.

Use $e$ at $1$ and its images under the rotations
\[
 S(\varphi,u)=(-\varphi,1-u),\qquad T(\varphi,u)=(\varphi-1,u)
\]
at $-1$ and $0$, respectively. Both preserve area on $\Sigma$.
Each chart then has cap size greater than $1-a_r$ on $J_{i,r}\times I$
at its meridian $i$. At level $1$ the same bound holds on $Z\cup C_-$
for the chart at $1$ and on $Z\cup C_+$ for the chart at $-1$.
At level $N$ it holds on both polar caps for both charts.

\emph{The covering.}
Take north balls at $1$ and $0$ and a south ball at $-1$.
Consider the half-turn $[w_0:w_1]\mapsto[w_1:w_0]$ of $F$. It exchanges
the poles, sends $h$ to $1-h$, and is the time-one map of a Hamiltonian
on $F$. Apply to the ball at $0$ the time-one map of this Hamiltonian
multiplied by a smooth cutoff on $\Sigma$. Choose the cutoff
equal to one near $[\eta,1]\times I$ and zero near $[-1,-\eta]\times I$.
On these two disjoint rectangles its differential vanishes, so the flow
fixes the base point and acts on $F$ by the half-turn or the identity,
respectively. Thus consecutive meridians supply opposite caps between
them on the band outside $Z$ (Figure~\ref{fig:quadric-base}).

\begin{figure}[htbp]
\centering
\begin{tikzpicture}[x=3.0cm,y=1.65cm,font=\footnotesize]
 \fill[black!18] (0,0) rectangle (3,.14);
 \fill[black!18] (0,.86) rectangle (3,1);
 \fill[black!18] (0,.14) rectangle (.09,.86);
 \fill[black!18] (2.91,.14) rectangle (3,.86);
 \draw (0,0) rectangle (3,1);
 \draw[thin] (0,.14)--(3,.14) (0,.86)--(3,.86)
             (.09,.14)--(.09,.86) (2.91,.14)--(2.91,.86);
 \draw[densely dashed] (1,.14)--(1,.86) (2,.14)--(2,.86);
 \node at (.54,.50) {balls $0,1$};
 \node at (1.50,.50) {balls $1,-1$};
 \node at (2.46,.50) {balls $-1,0$};
 \node[left] at (0,.50) {$Z$};
 \node[right] at (3,.50) {$Z$};
 \node[right] at (3,.07) {$C_-$};
 \node[right] at (3,.93) {$C_+$};
 \foreach \x/\lab in {0/0,1/1,2/{-1},3/0}
   \draw (\x,0)--(\x,-.045) node[below] {$\lab$};
\end{tikzpicture}
\caption{Fibers covered by each pair of balls, in longitude and height
coordinates on $\Sigma$. The vertical sides are identified and each
horizontal edge collapses to a pole. Balls $1,-1$ cover the shaded
regions. Ball $0$ has south caps on the left white rectangle and north
caps on the right one.}
\label{fig:quadric-base}
\end{figure}
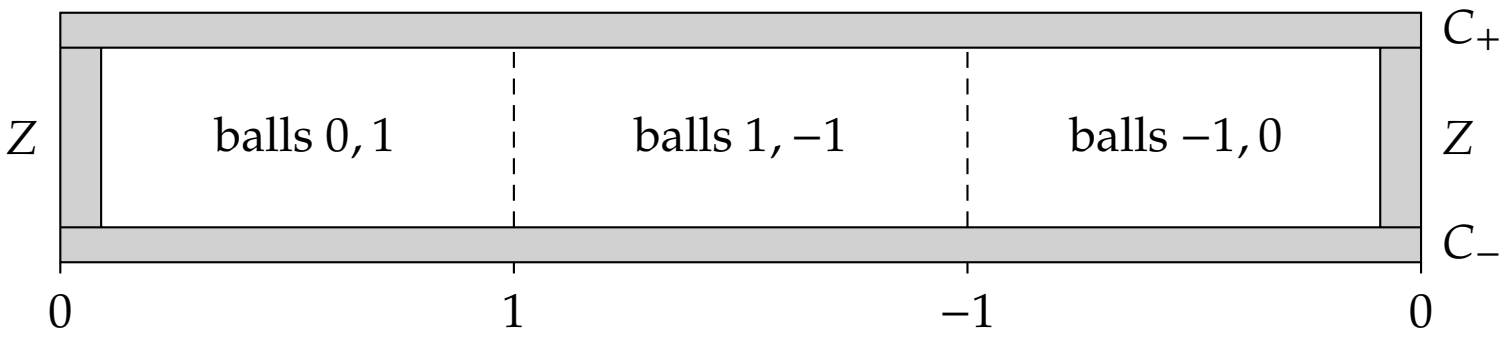

It suffices in each fiber to find opposite caps at levels $r,s$ with
$r+s\le N+1$, since their sizes sum to more than
$2-(r+s)/(N+1)\ge1$. On the band outside $Z$, divide each interval
between consecutive meridians into $N$ equal closed subintervals.
A subinterval numbered $r$ from one end is numbered $N+1-r$ from the
other, so its points satisfy the bounds at these two levels.
On $Z$ the balls at $1,-1$ supply levels $(1,1)$, on $C_-$ they supply
$(1,N)$, and on $C_+$ they supply $(N,1)$. This covers every fiber.
The dimension bound in Proposition~\ref{prop:bounds} gives minimality.

\end{proof}

\section{A covering construction in the open cell}\label{sec:grids}

Let $(M,\omega)$ be a compact connected K\"ahler manifold of complex
dimension $n\ge2$. Suppose an open cell is symplectomorphic to a bounded
convex domain $\Omega\subset(\C^n,\om)$ containing the open unit ball
$B=B^{2n}(1)$ centered at the origin. Identify $\Omega$ with its image.
Assume $Z=M\setminus\Omega$ is a finite disjoint union of embedded
complex cells $S\simeq\C^j$, $j<n$, where the identification is
biholomorphic and $\overline S\setminus S$ is a union of cells of
smaller dimension. Thus $Z$ has measure zero for $\omega^n/n!$, which
on $\Omega$ is Lebesgue measure. A \emph{unit ball} is the image of a
symplectic embedding of $B$ and has volume $v=\pi^n/n!$.

\begin{proposition}\label{prop:lastball}
If $\vol M=Dv$ for a real number $D>0$, then $M$ admits
a cover by $k+1$ unit balls, where $k=\max\{3,n,\lfloor D\rfloor\}$.
\end{proposition}

Fix a closed round ball $R\subset B$ about the origin with
$\vol R>(D-k)v$. This is possible since $D<k+1$. The last chart will
contain $R$. We cover $Z$ by at most $n$ unit balls containing $R$ and
add copies of $B$ to obtain $k$ balls. The set $\Omega\setminus R$ can
then be divided into $k$ pieces, each of volume strictly below $v$.
We use Hamiltonian cube exchanges twice in $\Omega$. The first moves
leave a compact remainder of volume less than the volume available in
each ball. For the second moves it suffices that the last ball contain
the points of this remainder lying on cube boundaries in every grid.
Section~\ref{subsec:complete-cover} constructs it.

\subsection{Isotopies and the lower-dimensional cells}\label{subsec:isotopy}

\begin{lemma}\label{lem:isotopy}
Let $(V,\sigma)$ be an open symplectic manifold and let
$j\colon V\to(W,\omega)$ be a symplectic embedding of positive
codimension. Suppose a smooth
isotopy of embeddings $f_t\colon V\to W$ starts at $j$ and ends with
$f_1(V)\subset U$ for an open $U\subset W$. There is a symplectic
isotopy from $j$ to an embedding into $U$. If the $f_t$ are fixed on
a neighborhood of a closed set $A\subset V$, the symplectic isotopy
can be chosen fixed near $A$, provided every compact subset of $A$
has arbitrarily small open neighborhoods in $V$ whose complements
have no compact connected components.
\end{lemma}
\begin{proof}
We prove the relative assertion. Taking $A=\varnothing$ gives the
first assertion, since $V$ is open and has no compact connected components.
Choose a symplectic connection on $TW$. Parallel transport of
$df_{(1-s)t}(x)$ along $u\mapsto f_u(x)$ from $(1-s)t$ to $t$ gives,
for $0\le s\le1$, a homotopy from $df_t$ through bundle monomorphisms
to a symplectic monomorphism over $f_t$, the parallel transport of
$dj(x)$. This defines a formal
symplectic isotopy starting at $j$. The cohomological hypothesis
$f_t^*[\omega]=[\sigma]$ in Gromov's theorem
\cite[Theorem~12.1.1]{EliashbergMishachev2002IntroductionHPrinciple}
follows from the homotopy formula
\[
 f_t^*\omega-\sigma
   =d\int_0^t f_u^*(\iota_{\dot f_u}\omega)\,du .
\]
Near $A$ the paths are constant, so the primitive vanishes there and
the formal data agree with those of $j$ throughout.

The neighborhood hypothesis on $A$ is the access-to-infinity condition
in the formulation of Gromov's theorem by Eliashberg, Ogawa and Yoshiyasu
\cite[Theorem~3.1]{EliashbergOgawaYoshiyasu2021StabilizedConvexSymplectic}.
Since $U$ is open and $f_1(V)\subset U$, the endpoint data define a
formal symplectic embedding into $U$, genuine near $A$. Part~(3)
gives a formal isotopy in $U$, fixed near $A$, from these data to a
symplectic embedding $j_1\colon V\to U$. Concatenating the two formal
isotopies in $W$ joins $j$ to $j_1$ relative to $A$. These embeddings
agree near $A$, so part~(4) in $W$ gives the required symplectic
isotopy fixed near $A$.
\end{proof}

\begin{lemma}\label{lem:ambient-extension}
Let $j_t\colon N\to(W,\omega)$ be a smooth isotopy of embeddings such
that $\alpha_t=j_t^*(\iota_{\dot j_t}\omega)=dh_t$ for a smooth family
of functions $h_t$. For every compact $K\subset N$ there is a
compactly supported Hamiltonian isotopy $\phi_t$ of $W$ satisfying
$\phi_t\circ j_0=j_t$ on $K$. If $j_0$ is proper and $\dot j_t,h_t$
vanish outside a common compact set for all $t$, this equality can
be achieved on all of $N$.
\end{lemma}
\begin{proof}
Along the moving image prescribe
\[
 H_t\circ j_t=h_t,\qquad (dH_t)_{j_t(x)}
                    =\omega_{j_t(x)}(\dot j_t(x),\,\cdot\,).
\]
These data agree on tangent vectors since $\alpha_t=dh_t$. In tubular
coordinates extend $h_t$ linearly in the normal variables using the
prescribed normal derivative. Near the trace of $K$ one can do this
smoothly in $t$ by restricting $j_t$ to a compact neighborhood of $K$.
A cutoff equal to one near the trace gives compact support.
Then $\iota_{X_{H_t}}\omega=dH_t$ gives the required velocity, and
uniqueness of flow lines proves the claim
\cite[\S1.2, p.~96]{Laudenbach1986HomotopieReguliereInactive}.
Under the additional hypotheses the map $(t,x)\mapsto(t,j_t(x))$
is a proper embedding, since $j_t=j_0$ off the common compact set.
The same extension on its image, with a cutoff equal to one near the
compact support of the prescribed data, realizes the motion on all of $N$.
\end{proof}

If $j_t^*\omega$ is independent of $t$, then
$d\alpha_t=\frac{d}{dt}j_t^*\omega=0$. On a coordinate ball, integration
along radii gives a primitive depending smoothly on $t$. This also
applies when the induced form is degenerate.

\begin{lemma}\label{lem:schubertballs}
Let $R\subset B$ be a closed round ball about the origin. At most $n$
unit balls cover $Z$, and each may be chosen to contain $R$.
\end{lemma}
\begin{proof}
Suppose the union $O$ of the balls already chosen contains all cells
of dimension less than $j$. For each $j$-cell $S$ the uncovered part
$T_S=S\setminus O$ equals $\overline S\setminus O$, since the frontier
of $S$ lies in lower-dimensional cells. Thus $T_S$ is compact.
For nonempty $T_S$ choose a coordinate
ball $V_S$ about $p_S$ containing $T_S$ with compact closure in $S$.
Work in $W=M\setminus R$. Move the finitely many centers $p_S$ to
distinct points of $B\setminus R$ by a Hamiltonian isotopy of $W$.
Indeed, one can move them successively along paths avoiding the other
centers and targets. Removing a closed ball or finitely many points
preserves path connectedness here, and cutoff Hamiltonian translations in
Darboux charts realize the motion along each path. For $j=0$ the
inverse image of $B$ under the time-one map already covers every $T_S$.

For $j>0$, start by shrinking each $V_S$ about $p_S$ in its cell
coordinates. Then apply the isotopy of the centers. With sufficient
shrinkage, the final image of the disjoint union $V=\bigsqcup_S V_S$
lies in $B\setminus R$. This is a smooth isotopy of embeddings in $W$ because
the initial contractions stay in disjoint cells and the subsequent
motion is ambient. The inclusion of $V$ is symplectic of positive
codimension, since its cells are complex and $j<n$. Apply
Lemma~\ref{lem:isotopy} once to $V$, with target $B\setminus R$.
The resulting velocity form is exact on each coordinate ball, so
Lemma~\ref{lem:ambient-extension} realizes the isotopy on the compact
union of the $T_S$ by a Hamiltonian diffeomorphism $\phi$ supported
in $W$. Its inverse image of $B$ contains $R$ and every $T_S$.
The induction thus uses at most one ball per dimension.

\end{proof}

\subsection{Hamiltonian exchanges of cubes}

All maps compactly supported in $\Omega$ are extended by the identity
to $M$. In translated unitary coordinates, a dyadic grid of mesh
$h=2^{-s}$ consists of the closed coordinate cubes of side $h$.
Write $N_\eta(F)$ for the open Euclidean $\eta$-neighborhood of $F$.

\begin{lemma}\label{lem:exchange}
Let $A\subset\Omega$ be compact, $U\subset M$ open and $G\subset\Omega$
connected and open. Suppose $A\setminus U\subset G$ and
$\vol(G\cap U)>\vol A$. In any translated unitary coordinates, each
sufficiently fine dyadic grid has a finite collection of cubes in $G$
with the following property. If $F$ is the union of their boundaries,
then for every $\eta>0$ there is a Hamiltonian diffeomorphism $\psi$
compactly supported in $G$ such that $\psi(A\setminus N_\eta(F))\subset U$.
\end{lemma}
\begin{proof}
If $A_0=A\setminus U$ is empty, take a cube in $G\cap U$ and the
identity map. Otherwise, since
\[
 \vol\bigl((G\cap U)\setminus A\bigr)
 \ge\vol(G\cap U)-\vol(A\cap U)>\vol A_0,
\]
choose finitely many closed boxes in $(G\cap U)\setminus A$ with
disjoint interiors and total volume greater than $\vol A_0$. Join these
boxes and $A_0$ in a connected open neighborhood $V$ compactly
contained in $G$, using a finite cover by small balls and paths in $G$.

Use all cubes meeting $A_0$ as sources and cubes contained in the
boxes as possible targets. The sources lie in the closed
$\sqrt{2n}\,h$-neighborhood of $A_0$, whose volume tends to $\vol A_0$.
The target cubes approximate the boxes from within. Thus at every
sufficiently fine mesh there are more targets than sources, since all
cubes have equal volume and disjoint interiors. We can also require
that every cube meeting $V$ lie in $G$ because $\overline V$ is compact
in $G$. Assign distinct targets to the sources.
Use the finite collection of grid cubes whose interiors meet $V$ and
let $F$ be the union of their boundaries. This collection contains
every source and target. Its facet-adjacency graph is connected because
two interior points in $V$ can be joined in $V$ by a polygonal path
crossing facets transversely and avoiding faces of codimension at least two.

For any $0<\tau<\min\{\eta,h/2\}$, let the kernel of a cube be its
closed concentric cube of side $h-2\tau$. Let $Q_0,\ldots,Q_m$ be
distinct cubes of the collection in which consecutive cubes share a
facet. Katok's Hamiltonian transposition exchanges the kernels of $Q_0$
and $Q_m$, is supported in $Q_0\cup\cdots\cup Q_m$, and is the identity
on the kernel of every other grid cube, including
$Q_1,\ldots,Q_{m-1}$
\cite[Lemma~3.1 and its proof, pp.~546--549 of the English translation]{Katok1973ErgodicPerturbationsDegenerate}.
Since the graph is connected, such a chain joins every source to its
assigned target. Compose the corresponding transpositions. The sources
and targets are pairwise distinct, so each transposition is the
identity on the kernels of the other sources and targets. The
composition therefore maps every source kernel onto its target kernel
and is the identity on the kernel of every cube which is neither a
source nor a target. Outside $N_\eta(F)$, a point is either outside
the collection and fixed, or in a kernel. Every point of
$A\setminus U$ is in a source cube, and all target cubes are disjoint
from $A$. A point of $A\cap U$ in any other kernel is fixed. Thus
every point of $A\setminus N_\eta(F)$ ends in $U$.
\end{proof}

\subsection{Reduction to the common faces}

\begin{proposition}\label{prop:grid}
Let $k\ge2$ unit balls $U_i$ cover $Z$ and contain a common closed
round ball $R\subset B$ about the origin. Suppose
\[
               q=\frac{\vol(\Omega\setminus R)}{k}<v .
\]
By independent Hamiltonian moves in $\Omega$ one can arrange that the
$U_i$ contain closed subballs $C_i$, all of volume $v-\varepsilon$ for
some $\varepsilon>0$, such that
\[
 K=M\setminus\Bigl(\Int R\cup\bigcup_i\Int C_i\Bigr)
        \text{ is compact in }\Omega\setminus R,\qquad \vol K<\varepsilon .
\]
For any $k$ translated unitary coordinate systems one can then choose
finite collections of grid cubes with boundary unions $F_i$. If a unit
ball $V$ contains $R$ and $K\cap\bigcap_i F_i$, further independent
Hamiltonian moves of the $U_i$ give a cover together with $V$. The
$i$th move is supported in $\Omega\setminus C_i$. Its strip width can
be chosen after $V$ is fixed.
\end{proposition}
\begin{proof}
Use closed subballs of the same radius in the parametrizations of the
$U_i$. As the radius increases to one their interiors exhaust the $U_i$.
Since $Z$ and $R$ are compact, we can choose it so the interiors cover
$Z$, each contains $R$, and their common volume $v-\varepsilon$ exceeds $q$.

To keep the boundary of $R$ covered, protect its two opposite closed
hemispheres $E_1,E_2$ in $C_1,C_2$, respectively, and put
$E_i=\varnothing$ for $i>2$. Each $E_i$ has measure zero and
$\Omega\setminus E_i$ is path connected because the interior and exterior of
$R$ communicate through the opposite open hemisphere. Cut
$\Omega\setminus R$ by parallel hyperplanes into measurable sets $P_i$
of volume $q$. This is possible since the volume on one side varies
continuously with the cutting level. Choose compact $A_i\subset P_i$
with $\sum_i\vol(P_i\setminus A_i)<\varepsilon/2$.
Apply Lemma~\ref{lem:exchange} with target $\Int C_i$ in
$G=\Omega\setminus E_i$. The available target volume is
$v-\varepsilon>q\ge\vol A_i$, since $E_i$ and $Z$ have measure zero.
The grid boundaries also have measure zero. Choose each strip to meet
$A_i$ in volume less than $\varepsilon/(2k)$, and pull $(U_i,C_i)$ back
by its exchange map. Then $\Int C_i$ contains $A_i$ off the strip.
The maps fix neighborhoods of $Z$ and their respective $E_i$. Thus the
interiors still cover $Z$ and $\partial R$, and the compact remainder
$K$ lies in $\Omega\setminus R$, with $\vol K<\varepsilon$.

For the second application use this same $K$ in each of the prescribed
coordinate systems. The open set $G_i=\Omega\setminus C_i$ is path
connected. Indeed, a path in $M$ with endpoints outside $C_i$ can be
rerouted around $C_i$ in an exterior collar of its connected boundary.
For endpoints in $G_i$, perturb the resulting path in $M\setminus C_i$
relative to its endpoints to be transverse to every cell of $Z$. All
these cells have real codimension at least two, so the path misses $Z$.
Now $K\setminus U_i\subset G_i$ and
$\vol(G_i\cap U_i)=\vol(U_i\setminus C_i)=\varepsilon>\vol K$.
Lemma~\ref{lem:exchange} therefore gives the desired grids with target
$U_i$ and support in $G_i$. A common mesh can be chosen below the
thresholds for all $k$ systems. Fix their boundary unions $F_i$.

Once $V$ is given, the continuous function
$x\mapsto\max_i\operatorname{dist}(x,F_i)$ is positive on the compact
set $K\setminus V$. If this set is nonempty, take $\eta>0$ below the
minimum. Every point there then lies outside one of the strips
$N_\eta(F_i)$ and belongs to the corresponding pullback of $U_i$.
These last exchanges fix the respective $C_i$, whose interiors
together with $R\subset V$ cover $M\setminus K$. If $K\subset V$ the
cover is already complete.
\end{proof}

\subsection{The dimension and position of the common faces}

\begin{lemma}\label{lem:directions}
For each $k\ge1$ there are $k$ translated unitary coordinate systems
with the following properties for all dyadic meshes and finite collections
of grid cubes. If $F_i$ is the union of the cube boundaries in the $i$th
collection, then $\bigcap_i F_i$ is a finite polyhedron of dimension at
most $2n-k$ for $k\le 2n$, and is empty for $k>2n$. For $k\ge2$, every
nonempty intersection of one facet from each collection lies in an affine
symplectic plane of real codimension two.
\end{lemma}

\begin{proof}
Choose the unitary frames successively. Require every real coordinate
normal $w$ of the next frame to avoid the span of any set of at most
$2n-1$ normals from distinct earlier frames, and to satisfy
$\om(u,w)\ne0$ for every earlier normal $u$. These conditions exclude
only finitely many proper linear subspaces for each $w$. They can be
met simultaneously because in a uniformly distributed unitary frame each
specified normal is uniform on the real unit sphere, and each excluded
subspace has measure zero there.

Thus any $k\le2n$ facets from distinct grids have independent normals.
Their intersection is a convex polytope of dimension at most $2n-k$.
For $k\ge2$ the supporting hyperplanes of any two intersect in a
translate of $\operatorname{span}(Ju,Jw)^{\om}$, where $J$ is
multiplication by $i$. This is a symplectic plane of real codimension
two since $\om(Ju,Jw)=\om(u,w)\ne0$.

For $k>2n$, the first $2n$ grids have at most countably many common
points over all dyadic meshes. Choose the origin of the next grid so
that its facet hyperplanes miss all these points. Each point and dyadic level
excludes only a hyperplane of origins. Further grids cannot create
a common point. Taking the finite union over the selected facets gives
the stated claims for the cube boundaries.
\end{proof}

\subsection{Moving the common faces into one ball}\label{sec:critical}

\begin{lemma}\label{lem:criticalfaces}
Let $B$ be an open round ball in a convex open set
$\Omega\subset\mathbb R^{2n}$, $n\ge2$, and $R\subset B$ a concentric
closed ball. Let $P\subset\Omega\setminus R$ be a finite affine
simplicial complex of dimension at most $n$. If $P$ has $n$-simplices,
assume $n\ge3$ and each such simplex lies in an affine symplectic
$(2n-2)$-plane. Then a compactly supported Hamiltonian diffeomorphism
of $\Omega\setminus R$ sends $P$ into $B$.
\end{lemma}

\begin{proof}
We use the following radial isotopy twice. Given concentric balls
$C\subset D\subset\Omega$, with $C$ closed and $D$ open, choose a smooth
strictly increasing function $h(r)\le r$ equal to $r$ near $C$ and
bounded above by a number smaller than the radius of $D$. One can
obtain $h$ by letting its positive derivative decrease to an integrable
tail just outside $C$. With the common center as origin, the radial
maps with radii $(1-t)r+th(r)$ embed $\Omega$ into itself by convexity,
fix a neighborhood of $C$, and end inside $D$.

Choose a concentric ball $B_0$ with $R\subset B_0\subset\overline B_0\subset B$
and let $S$ be the $(n-1)$-skeleton of $P$. The space $X=\Omega\setminus R$
is path connected since radial segments join all its points to a sphere
in $B_0\setminus R$. If $S$ is nonempty, join its components
by polygonal arcs in $X$ and subdivide. The resulting connected finite
complex still has dimension less than $n$. The radial isotopy with $C=R$ and $D=B_0$ moves it off
the relatively closed set $X\setminus B_0$, so the isotopy theorem of
Biran and Cieliebak gives a compactly supported Hamiltonian
diffeomorphism $\Phi$ of $X$ with $\Phi(S)\subset B_0$
\cite[p.~728 and Theorem~6.1.1, p.~744]{BiranCieliebak2001SymplecticTopologySubcritical}.
For empty $S$ take the identity. If $P=S$, this proves the lemma.
Otherwise put
\[
 P'=\Phi(P),\qquad S'=\Phi(S),\qquad
 W=\Omega\setminus(R\cup S'),\qquad N=P'\setminus S'.
\]
The components $T$ of $N$ are the images of the open $n$-simplices.
Each $T$ is closed in $W$, since its boundary in $P'$ lies in $S'$.

The form induced on an open face can be degenerate. To apply the
relative form of Lemma~\ref{lem:isotopy}, we thicken each face in its supporting
symplectic plane before applying $\Phi$. Take open transverse
$(n-2)$-disks in the plane, of smooth positive radius decreasing to
zero at the boundary of the simplex. The finitely many $T$ are
disjoint closed subsets of $W$. Choose disjoint open neighborhoods of
them there and choose the disk radii small enough that the image $V_T$
of each thickening lies in the corresponding neighborhood. Rescaling
the transverse disks identifies the pair with
\[
        (V_T,T)\simeq
        (\R^n\times B^{n-2}(1),\,\R^n\times\{0\}).
\]
Thus $V=\bigcup_T V_T$ is an open symplectic manifold embedded in $W$
in codimension two.

Now use the same radial isotopy with $C=\overline B_0$ and $D=B$.
Since it fixes $R\cup S'$ and is injective, its restriction to $V$
takes values in $W$. It is stationary near the closed set
$A=N\cap\overline B_0$ and ends in $B\cap W$.

Every compact subset of $A\cap T$ has arbitrarily small neighborhoods
in $V_T$ of the form $O\times B^{n-2}(\epsilon)$, with
$0<\epsilon<1$. From each point of the complement, a path at fixed
base point with increasing transverse radius escapes every compact set
in $V_T$. At transverse coordinate zero the base point lies outside $O$
and either choice of a ray works even when $n-2=1$. Thus the complement
has no compact component. Taking the union over the faces verifies the
relative hypothesis of Lemma~\ref{lem:isotopy}. Applied to all of $V$
in $W$ with target $B\cap W$, it gives a symplectic isotopy fixed near
$A$ and ending in that target.

Write $j_t$ for its restriction to $N$. The form $j_t^*\om$ is
independent of $t$, so $\alpha_t=j_t^*(\iota_{\dot j_t}\om)$ is
closed. All velocities vanish outside the common compact set
$P'\setminus B_0$, which lies in $N$ since $S'\subset B_0$.
On each $T\simeq\R^n$, take a primitive
of $\alpha_t$ smooth in $t$ by radial integration. It is constant
on the connected exterior of a coordinate ball containing all the
supports there. Subtracting this constant gives primitives with common
compact support on $N$. The initial inclusion of $N=P'\cap W$ is
proper. Lemma~\ref{lem:ambient-extension} therefore realizes $j_t$ on
all of $N$ by a compactly supported Hamiltonian isotopy of $W$.
Extend its time-one map by the identity across $S'$. It sends $N$
into $B$ and fixes $S'\subset B_0$. Its composition with $\Phi$
has the required support and sends $P$ into $B$.
\end{proof}

\subsection{Proof of the covering proposition}\label{subsec:complete-cover}

\begin{proof}[Proof of Proposition~\ref{prop:lastball}]
Let $k$ be as in the statement. Then $k\ge n$, $k\ge3$ and $D<k+1$.
Choose the closed round ball $R\subset B$ as above with
$r=\vol R>(D-k)v$. Lemma~\ref{lem:schubertballs} gives at most $n$
unit balls covering $Z$ and containing $R$. Add copies of $B$ to
obtain $k$ balls. Since $\vol(\Omega\setminus R)/k=(Dv-r)/k<v$,
Proposition~\ref{prop:grid} gives a compact remainder
$K\subset\Omega\setminus R$. For its second set of exchanges use the
coordinates of Lemma~\ref{lem:directions}, with boundary unions $F_i$.
If $K$ is empty, the $k$ balls and $B$ already cover $M$.

Cover $K$ by the interiors of finitely many closed cubes contained
in $\Omega\setminus R$. Write $H$ for their union and put
$P=H\cap F_1\cap\cdots\cap F_k$. This is a finite union of convex
polytopes, each cut out by a cube of $H$ and one facet from each grid.
The finite arrangement of the facet hyperplanes of all the cubes gives a common
subdivision. Its barycentric subdivision triangulates $P$ with each
simplex contained in one of the original polytopes. By
Lemma~\ref{lem:directions}, $P$ is empty if $k>2n$ and otherwise has
dimension at most $2n-k\le n$. If an $n$-simplex occurs, then $k=n\ge3$ and its supporting facets
place it in an affine symplectic $(2n-2)$-plane.
Lemma~\ref{lem:criticalfaces} therefore gives a compactly supported
Hamiltonian diffeomorphism $\Phi$ of $\Omega\setminus R$ taking $P$ into $B$.

Extend $\Phi$ by the identity to $M$. The unit ball $\Phi^{-1}(B)$
contains $R$ and $K\cap\bigcap_i F_i\subset P$. The final exchanges
of Proposition~\ref{prop:grid} now complete the cover.
\end{proof}

\section{Minimal atlases of Hermitian symmetric spaces}\label{sec:geometry}

\begin{proof}[Proof of Theorem~\ref{thm:weighted} and Corollary~\ref{thm:main}]
By common rescaling take $\min_i c_i=1$. The Schubert areas on the
factors give $\cG=\pi$ by Proposition~\ref{prop:flag-width}.
With~\eqref{eq:weighted-volume}, Proposition~\ref{prop:bounds} gives
the lower bound $k+1$, where $k=\max\{n,\lfloor D_c\rfloor\}$.
We construct that many unit balls.

For each irreducible factor, in the notation of
Section~\ref{subsec:flag-setup}, $M_i\subset\mathbb P(V_i)$ is the orbit
of the line $o_i$ of a highest weight vector $v_i$ in a fundamental
representation $V_i$ of a simple group $G_i$. Let $Y_i\subset M_i$ be
the hyperplane section on which the component along $v_i$ vanishes, in
the decomposition of $V_i$ into weight spaces. Realize the noncompact
dual of $M_i$ as a bounded circled symmetric domain
$\Omega_i\subset\C^{n_i}$. It is convex \cite[Corollary~4.6]{Loos1977BOOKBoundedSymmetricDomains}.
Symplectic duality gives a symplectomorphism
\[
  \Phi_i:(\Omega_i,\om)\longrightarrow
       (M_i\setminus Y_i,\omega_{\FS,i}),
       \qquad \Phi_i(0)=o_i
\]
\cite[Section~2.4 and Theorem~1.1(D),(S)]{DiScalaLoi2008SymplecticDualitySymmetric}.
In the normalization used here $B^{2n_i}(1)\subset\Omega_i$
\cite[(26), (28)--(31)]{LoiMossaZuddas2015SymplecticCapacitiesHermitian}.

The set $M_i\setminus Y_i$ is the open Schubert cell through $o_i$,
that is, the orbit $U^-\!\cdot o_i$ of the unipotent group $U^-$ of the
negative roots of $G_i$. Indeed, for $u\in U^-$ the vector $uv_i-v_i$ is
a sum of vectors of weights lower than the highest weight $\varpi$ of
$V_i$, so $U^-\!\cdot o_i\subset M_i\setminus Y_i$. The other orbits of
$U^-$ are the sets $U^-\dot w\cdot o_i$, where $\dot w\in G_i$ represents
an element $w$ of the Weyl group with $w\varpi\ne\varpi$. The vector
$u\dot wv_i$ is a sum of vectors of weights at most $w\varpi$, which is
lower than $\varpi$. So these orbits lie in $Y_i$. All these cells are
complex affine spaces, and the frontier of each consists of cells of
smaller dimension
\cite[Proposition~8.5.1 and 8.5.4]{Springer1998BOOKLinearAlgebraicGroups},
\cite[\S1.2]{Brion2005InCollectionLecturesGeometryFlag}.

The product of these charts, preceded in factor $i$ by
$z_i\mapsto z_i/\sqrt{c_i}$, pulls $\omega_c$ back to $\om$.
Its domain $\prod_i\sqrt{c_i}\,\Omega_i$ is bounded and convex and
contains the unit ball since $\sum_i|z_i|^2<1$ implies
$|z_i/\sqrt{c_i}|<1$ for every $i$. The complementary product cells
are complex affine spaces, and in the frontier of a product cell at
least one factor drops in dimension. This verifies all the open-cell
hypotheses for any number of factors.

Thus whenever $n\ge2$ and $k\ge3$, Proposition~\ref{prop:lastball}
on this product cell gives $k+1$ unit balls. The remaining cases have $n\le2$.
The irreducible ones are $\CP^1$ and $\CP^2$
\cite[Chapter~X]{Helgason2001BOOKDifferentialGeometryLie}, and their
$n+1$ projective charts suffice. The only other possibility is
$\CP^1\times\CP^1$ with $D_c=2\mu<3$, covered by
Proposition~\ref{prop:quadric}. At $\mu=3/2$ the open-cell construction
gives four balls, as required by the lower bound. Undoing the rescaling
gives each ball capacity $\pi\min_i c_i$. With all weights equal to
one, $D_c=D$ is an integer, proving the corollary as well.
\end{proof}

\begin{remark}\label{rem:construction-scope}
In complex dimension $n\ge3$ the open-cell construction also recovers
the covers in the range $D_c\ge2n$ of the Rudyak--Schlenk theorem.
The dimension bound $2n-k$ describes the work needed for the last ball.
When $D_c<n+1$, middle-dimensional faces can occur, as for the standard
forms on $Q^n$, $\Gr(2,5)$ and $\CP^1\times\CP^m$ ($m\ge2$).
For $n+1\le D_c<2n+1$ only the skeleton argument of
Lemma~\ref{lem:criticalfaces} is needed. The dimension bounds for
$\Gr(2,6)$, $\CP^2\times\CP^2$ and $\operatorname{OGr}^{+}(5,10)$
are respectively $2,2,8$. For $D_c\ge2n+1$ the common faces are empty.
On a surface the open-cell proof uses at least four balls because a
two-dimensional face in a symplectic plane has no transverse direction
in that plane for the thickening. The separate three-ball construction
is used exactly on the split quadric with $1\le\mu<3/2$.
\end{remark}

\bibliographystyle{IEEEtranSA_noonline_comma_after_quotes}
\bibliography{Biblio}
\end{document}